\documentclass[runningheads]{llncs}

\usepackage[T1]{fontenc}
\usepackage{amsmath, mathtools}
\usepackage{newtxtext}
\usepackage[varvw]{newtxmath}
\usepackage{graphicx}

\usepackage{algorithm}
\usepackage{algpseudocode}
\floatname{algorithm}{Procedure} % Remplace "Algorithm" par "Procedure"

\usepackage{hyperref}
\hypersetup{
	colorlinks = true,   % Colore le texte du lien au lieu de mettre un rectangle autour
	allcolors  = blue    % Définit la couleur bleue pour tous les liens (citations, URL, sections, etc.)
}

\usepackage{tikz}
\usepackage{xcolor}

\usepackage{soul}
\sethlcolor{yellow!40} % Nuance de jaune stabilo (ajustable : yellow!30, yellow!50, etc.)

\definecolor{oldpts}{RGB}{255, 200, 0}
\definecolor{newpts}{RGB}{0, 0, 255}
\definecolor{commonpts}{RGB}{0, 150, 0}

\newcommand{\IN}{\mathbb{N}}
\newcommand{\IZ}{\mathbb{Z}}
\newcommand{\IR}{\mathbb{R}}
\newcommand{\IQ}{\mathbb{Q}}

\newcommand{\transpose}[1]{{#1}^T}
\newcommand{\un}{\mathbf{1}}
\newcommand{\zero}{\mathbf{0}}

\let\vec\relax
\newcommand{\vec}[1]{\mathbf{#1}}

\newcommand{\algoFS}{\textsc{FS}}
\newcommand{\algoB}{\textsc{Brun}}
\newcommand{\algoS}{\textsc{Selmer}}
\newcommand{\algoX}{\textsc{X}}
\newcommand{\algoFSB}{\textsc{FS}+\textsc{Brun}}
\newcommand{\algoFSS}{\textsc{FS}+\textsc{Selmer}}

\newcommand{\bfM}{\mathbf{M}}
\newcommand{\MFS}{\bfM^{\textup{FS}}}
\newcommand{\MB}{\bfM^{\textup{B}}}
\newcommand{\MS}{\bfM^{\textup{S}}}

\newcommand{\body}{\mathcal{B}}
\newcommand{\legs}{\mathcal{L}}
\newcommand{\vT}{\vec{T}}
\newcommand{\vH}{\vec{H}}

\begin{document}
	\sloppy
	
	\title{Constructing an Irrational Thin Connected Discrete Plane via Hybrid Continued Fractions}
	\titlerunning{Thin Connected Discrete Planes via Hybrid MCF}
	
	\author{Shigeki Akiyama\inst{1} \and
		Damien Jamet\inst{2} \and
		Lama Tarsissi\inst{3,4}}
	\authorrunning{S. Akiyama et al.}
	
	\institute{Institute of Mathematics, University of Tsukuba, 1-1-1 Tennodai, Tsukuba, Ibaraki 305-8571, Japan\\
		\email{akiyama@math.tsukuba.ac.jp}
		\and
		Université de Lorraine, CNRS, Inria, LORIA, UMR 7503, F-54506 Vand{\oe}uvre-l{\`e}s-Nancy, France\\
		\email{damien.jamet@loria.fr}
		\and
		LIGM, Univ Gustave Eiffel, CNRS, ESIEE Paris, F-77454 Marne-la-Vall{\'e}e, France
		\and
		Sorbonne University Abu Dhabi, PO Box 38044, Abu Dhabi, UAE\\
		\email{lama.tarsissi@sorbonne.ae}}
	
	\maketitle
	
	\begin{abstract}
	We study the recursive construction of connected arithmetic discrete planes with totally irrational normal vectors using hybrid multidimensional continued fraction (MCF) algorithms. Combining the Fully Subtractive ($\algoFS$) strategy with $\algoB$ or $\algoS$ reductions via a triangle-inequality switching rule, we extend Jamet et al.'s rational recursive doubling framework to the totally irrational setting. On a periodic $\algoFSB$ orbit with complex unstable eigenvalues, we prove that $\body_\infty$ coincides with the full arithmetic discrete plane $\mathcal{P}(\vec{v}_0, \omega_\infty)$. Moreover, it is $2$-connected with $\Omega(\vec{v}_0) \le \omega_\infty < \|\vec{v}_0\|_1$, strictly thinner than the standard discrete plane (thickness $\|\vec{v}_0\|_1$). Conversely, we demonstrate through a counterexample having only real eigenvalues that this totality property can fail.

	\end{abstract}

% =============================================================
% 1. INTRODUCTION
% =============================================================
\section{Introduction}

An \emph{arithmetic discrete plane} with normal vector $\vec{v} \in \IR_{>0}^3$ and thickness $\omega > 0$ is the set of integer points
\[
\mathcal{P}(\vec{v}, \omega) = \bigl\{ \vec{x} \in \IZ^3 \;\big|\; 0 \le \langle \vec{x}, \vec{v} \rangle < \omega \bigr\}.
\]
The thickness $\omega$ directly governs the topological properties of $\mathcal{P}(\vec{v}, \omega)$~\cite{Reveilles91,AndresAS97}. The most common model is the \textbf{standard discrete plane} ($\omega = \|\vec{v}\|_1 = v_1 + v_2 + v_3$), which forms a stepped surface that is always face-connected ($2$-connected)~\cite{Reveilles91,DomenjoudJT09}.

However, the standard thickness is not minimal for connectivity: a plane can remain $2$-connected even when it is strictly thinner than the standard one ($\omega < \|\vec{v}\|_1$). This led to the study of the \emph{connecting thickness} $\Omega(\vec{v})$, defined as the infimum of all thicknesses $\omega$ for which $\mathcal{P}(\vec{v}, \omega)$ is $2$-connected~\cite{DomenjoudJT09,JametT09,BertheJJP13,DomenjoudProvencalVuillon14}.

Discrete planes can also be generated combinatorially, for instance through substitutions, continued fractions, or factorizations~\cite{ArnouxBEI01,ArnouxBS04,Fernique09,Roussillon25}. In particular, Jamet, Lafreni{\`e}re, and Proven{\c c}al~\cite{JametLP16} extended the 2D Euclidean recursive doubling of discrete lines to 3D rational planes ($\vec{v} \in \IN^3$). Motivated by connectivity, they combined the \emph{Fully Subtractive} ($\algoFS$) algorithm with Brun's ($\algoB$) or Selmer's ($\algoS$) reductions to guarantee termination when the triangle inequality fails ($v_1 + v_2 \le v_3$). Their hybrid process constructs a finite pattern that tiles an entire discrete plane of sub-standard thickness $\Omega(\vec{v}) \le \omega \le \|\vec{v}\|_1 - 2$~\cite{JametLP16}.

In the present paper, we extend this recursive doubling scheme to arithmetic discrete planes with \emph{totally irrational} normal vectors ($\dim_\IQ(v_1, v_2, v_3) = 3$).
In this setting, the process no longer terminates; instead, starting from $\mathbf{v}_0 = \mathbf{v}$, it generates an increasing sequence of finite patches $\body_n \subset \body_{n+1}$ whose limit object is $\body_\infty = \bigcup_{n\in\mathbb{N}} \body_n$. By construction, every point of $\body_\infty$ lies in the arithmetic discrete plane $\mathcal{P}(\mathbf{v}_0, \omega_\infty)$, where $\omega_\infty = \sum_{n=1}^{\infty} \langle \mathbf{T}_n, \mathbf{v}_0 \rangle$ is the asymptotic thickness (the cumulative height span of the patches along the normal direction $\mathbf{v}_0$).
This construction raises three main questions:
\begin{enumerate}
	\item \textbf{Convergence to zero:} Does $(\vec{v}_n)_{n \ge 0}$ converge to $\zero$ for every totally irrational vector?
	\item \textbf{Connectivity:} Are the patches $\body_n$ and the limit set $\body_\infty$ always $2$-connected?
	\item \textbf{Totality:} Does $\body_\infty$ coincide with $\mathcal{P}(\vec{v}_0, \omega_\infty)$, or can some lattice points in this strip be missed ($\body_\infty \subsetneq \mathcal{P}(\vec{v}_0, \omega_\infty)$)?
\end{enumerate}

The paper is organized as follows. Section~\ref{sec:background} reviews arithmetic discrete planes, $2$-connectivity, and the hybrid MCF algorithm. Section~\ref{sec:convergence} answers Questions~1 and~2 positively in full generality: Theorem~\ref{thm:global_convergence} proves that $\vec{v}_n \to \zero$ for all $\vec{v}_0 \in \Omega_+^3$ (distinct from weak/strong projective convergence of MCFAs~\cite{Schweiger2000}, this convergence to zero ensures that reductions exhaust $\vec{v}_0$ and yields $\omega_\infty$), while Theorem~\ref{thm:universal_connectivity} proves that $\body_n$ and $\body_\infty$ are unconditionally $2$-connected for any admissible sequence. Question~3 is answered negatively in general. For periodic orbits, generation uses a linear transformation $M_{\mathcal{P}}$ and translations $\vec{T}_n$, studied \textit{via} the eigenvalues of $M_{\mathcal{P}}$: Section~\ref{sec:favorable-orbit} treats a period-$6$ orbit with complex expanding eigenvalues, proving for this $\vec{v}_0$ that $\body_\infty = \mathcal{P}(\vec{v}_0, \omega_\infty)$ is $2$-connected and strictly thinner than the standard plane, whereas Section~\ref{sec:counterexample} gives a real-eigenvalue period-$4$ counterexample with a stationary backward point where totality fails. Section~\ref{sec:conclusion} reports an automated totality certification and open perspectives.

% =============================================================
% 2. BACKGROUND: DISCRETE PLANES AND HYBRID MCF
% =============================================================
\section{Basic notions}
\label{sec:background}

%\subsection{Arithmetic Discrete Planes and Topological Connectivity}

Let $\vec{v} = (v_1, v_2, v_3) \in \IR_{>0}^3$ and $\omega > 0$. With $\langle \cdot, \cdot \rangle$ denoting the standard inner product on $\IR^3$, the \emph{arithmetic discrete plane} with normal vector $\vec{v}$ and thickness $\omega$ is
\[
\mathcal{P}(\vec{v}, \omega) = \bigl\{ \vec{x} \in \IZ^3 \;\big|\; 0 \le \langle \vec{x}, \vec{v} \rangle < \omega \bigr\}.
\]
Two points $\vec{x}, \vec{y} \in \IZ^3$ are \emph{$2$-adjacent} (or face-adjacent) if $\|\vec{x} - \vec{y}\|_1 = 1$. A subset $S \subseteq \IZ^3$ is \emph{$2$-connected} if any two points in $S$ can be joined by a path of pairwise $2$-adjacent points in $S$.

The standard discrete plane $\mathcal{P}(\vec{v}, \|\vec{v}\|_1)$ is known to be $2$-connected for every $\vec{v} \in \IR_{>0}^3$~\cite{Reveilles91,DomenjoudJT09}. To find the thinnest connected plane, the \emph{connecting thickness} of $\vec{v}$ is defined as~\cite{JametT09}:
\[
\Omega(\vec{v}) = \inf \bigl\{ \omega > 0 \;\big|\; \mathcal{P}(\vec{v}, \omega) \text{ is } 2\text{-connected} \bigr\}.
\]
In general, $\Omega(\vec{v}) \le \|\vec{v}\|_1$, with strict inequality holding for many vectors~\cite{DomenjoudJT09,BertheJJP13}.

The arithmetic nature of the normal vector $\vec{v}$ determines the spatial organization of the plane, according to $\dim_\IQ(v_1, v_2, v_3)$ (the dimension of the $\IQ$-vector space spanned by $v_1, v_2, v_3$ in $\IR$):
With $d := \dim_\IQ(v_1, v_2, v_3)$ (dimension of $\operatorname{span}_\IQ\{v_1, v_2, v_3\}$), $\vec{v}$ is:
\begin{itemize}
	\item \emph{rational} ($d = 1$): normalizable to coprime $\vec{v} \in \IN^3$; $\mathcal{P}(\vec{v}, \omega)$ is periodic with a finite fundamental tile;
	\item \emph{partially irrational} ($d = 2$): $1$-periodic (periodic along one lattice direction, aperiodic transversely);
	\item \emph{totally irrational} ($d = 3$): aperiodic, requiring an infinite recursive process.
\end{itemize}

In dimension 2, applying the subtractive Euclidean algorithm to a normal vector $\vec{v} \in \IR_{>0}^2$ yields a recursive doubling of patterns $\body_n = \body_{n-1} \cup (\body_{n-1} + \vT_n)$ generating standard discrete lines, or equivalently Christoffel and Sturmian words~\cite{Lothaire02,BerstelLRS09}. To extend this construction to dimension 3, Jamet, Lafreni{\`e}re, and Proven{\c c}al~\cite{JametLP16} replaced the Euclidean reduction with multidimensional continued fraction (MCF) algorithms on $\IR_{>0}^3$. 

Subtractive MCF algorithms generalize the Euclidean algorithm by repeatedly subtracting a single component from others. While the \emph{Fully Subtractive} ($\algoFS$) algorithm (subtracting the smallest from the other two) is well suited for generating thin, connected structures~\cite{JametT09,BertheJJP13,DomenjoudProvencalVuillon14,DomenjoudProvencalVuillon16}, it fails to terminate on integer inputs whenever the components violate the triangle inequality (the two smallest sum to at most the largest), making the terminal state $\vec{v}_N = \transpose{(1\ 1\ 1)} = \un$ unreachable. To guarantee termination while preserving the thickness-reducing properties of $\algoFS$, Jamet et al.~\cite{JametLP16} introduced a hybrid strategy combining $\algoFS$ with algorithms that always terminate~\cite{Schweiger2000}: Brun's algorithm ($\algoB$), subtracting the median from the largest, and Selmer's algorithm ($\algoS$), subtracting the smallest from the largest.

Let $\sigma$ be a permutation sorting $\vec{v} = (v_1, v_2, v_3) \in \IR_{>0}^3$ ($v_{\sigma(1)} \le v_{\sigma(2)} \le v_{\sigma(3)}$). Then $\vec{v}$ is \emph{fully-friendly} if it has a unique minimum and strictly satisfies the triangle inequality:
\begin{equation}\label{eq:fully-friendly}
	v_{\sigma(1)} < v_{\sigma(2)} \quad \text{and} \quad v_{\sigma(1)} + v_{\sigma(2)} > v_{\sigma(3)}.
\end{equation}
The first condition prevents a zero coordinate (redundant for $\vec{v}_0 \in \Omega_+^3$ by $\IQ$-linear independence), while the second prevents $\algoFS$ from reducing to the 2D Euclidean algorithm on $(v_{\sigma(1)}, v_{\sigma(2)})$ alone.
The hybrid rule then applies an $\algoFS$ step whenever $\vec{v}$ is fully-friendly; otherwise, it falls back to a Brun or Selmer reduction $\algoX \in \{\algoB, \algoS\}$.

Each reduction step is given by a unimodular matrix $M_n \in \mathrm{SL}_3(\IZ)$ updating the column vector $\vec{v}_{n-1} \in \IR_{>0}^3$ via $\vec{v}_n = M_n \vec{v}_{n-1}$. For an $\algoFS$ step, the matrix depends only on the index $i \in \{1, 2, 3\}$ of the minimum component:
\[
\MFS_1 = \begin{psmallmatrix} \phantom{-}1 & \phantom{-}0 & \phantom{-}0 \\ -1 & \phantom{-}1 & \phantom{-}0 \\ -1 & \phantom{-}0 & \phantom{-}1 \end{psmallmatrix}, \quad
\MFS_2 = \begin{psmallmatrix} \phantom{-}1 & -1 & \phantom{-}0 \\ \phantom{-}0 & \phantom{-}1 & \phantom{-}0 \\ \phantom{-}0 & -1 & \phantom{-}1 \end{psmallmatrix}, \quad
\MFS_3 = \begin{psmallmatrix} \phantom{-}1 & \phantom{-}0 & -1 \\ \phantom{-}0 & \phantom{-}1 & -1 \\ \phantom{-}0 & \phantom{-}0 & \phantom{-}1 \end{psmallmatrix}.
\]
For the fallback rules ($\algoX \in \{\algoS, \algoB\}$), the matrix depends on the permutation $\sigma$ sorting the components ($v_{\sigma(1)} \le v_{\sigma(2)} \le v_{\sigma(3)}$). Selmer ($\algoS$) subtracts the smallest component $v_{\sigma(1)}$ from the largest $v_{\sigma(3)}$ (matrix $\MS_\sigma$), while Brun ($\algoB$) subtracts the median component $v_{\sigma(2)}$ from the largest $v_{\sigma(3)}$ (matrix $\MB_\sigma$). For instance, when $v_1 < v_3 < v_2$ (hence $\sigma = 132$), we have
\[
\MS_{132} = \begin{psmallmatrix} \phantom{-}1 & 0 & 0 \\ -1 & 1 & 0 \\ \phantom{-}0 & 0 & 1 \end{psmallmatrix} \quad \text{and} \quad
\MB_{132} = \begin{psmallmatrix} 1 & \phantom{-}0 & \phantom{-}0 \\ 0 & \phantom{-}1 & -1 \\ 0 & \phantom{-}0 & \phantom{-}1 \end{psmallmatrix}.
\]

Given a fixed fallback strategy $\algoX \in \{\algoB, \algoS\}$ as input (kept constant throughout execution), the fallback matrix $\mathbf{M}_\sigma^{\algoX}$ equals $\MB_\sigma$ if $\algoX = \algoB$ and $\MS_\sigma$ if $\algoX = \algoS$. Combining both rules, the transition matrix at step $n$ is $M_n = \textsc{TransitionMatrix}(\vec{v}_{n-1}, \algoX)$, defined by:
\begin{equation*}
\operatorname{TransitionMatrix}(\vec{v}, \algoX) = 
\begin{cases}
	\mathbf{M}_{\sigma(1)}^{\text{FS}} & \text{if } \vec{v} \text{ is fully-friendly}, \\
	\mathbf{M}_\sigma^{\algoX} & \text{otherwise (with } \algoX \in \{\algoB, \algoS\}).
\end{cases}
\end{equation*}

The overall recursive doubling is formalized in Procedure~\ref{algo:construction} (illustrated step by step in Fig.~\ref{fig:construction_fsb}; e.g., starting from $\vec{v}_0 \approx \transpose{(0.68\, 0.92\, 1.00)}$, step $n=1$ applies $M_1 = \MFS_1$ with $\delta_1 = 1$, giving $\vT_1 = \vec{e}_1$ and $\body_1 = \{\zero, \vec{e}_1\}$).
Starting from $\body_0 = \{\zero\}$, at each step $n \ge 1$ the patch doubles along the translation vector
\[
\vT_n = \transpose{M_1} \cdots \transpose{M_n} \vec{e}_{\delta_n},
\]
yielding $\body_n = \body_{n-1} \cup (\body_{n-1} + \vT_n)$, where $\delta_n \in \{1, 2, 3\}$ is the pivot index (the index of the component subtracted at step $n$).
\begin{algorithm}[!h]
	\caption{Recursive construction of an arithmetic discrete plane~\cite{JametLP16}}\label{algo:construction}
	\begin{algorithmic}[1]
		\Require Normal vector $\vec{v} \in \IR_{>0}^3$ (coprime in $\IN^3$ if rational), fallback rule $\algoX \in \{\algoS, \algoB\}$
		\State $n \gets 0, \quad \vec{v}_0 \gets \vec{v}, \quad \body_0 \gets \{\zero\}, \quad \vH_0 \gets \zero, \quad \legs_0 \gets \{\vec{e}_1, \vec{e}_2, \vec{e}_3\}$
		\While{$\vec{v}_n \neq \un$} \Comment{Runs indefinitely if $\vec{v}$ is totally irrational}
		\State $n \gets n + 1$
		\State $M_n \gets \textsc{TransitionMatrix}(\vec{v}_{n-1}, \algoX)$
		\State $\vec{v}_n \gets M_n \vec{v}_{n-1}$
		\State $\delta_n \gets \text{pivot index of } M_n$
		\State $\vT_n \gets \transpose{M_1} \cdots \transpose{M_n} \vec{e}_{\delta_n}$
		\State $\body_n \gets \body_{n-1} \cup (\body_{n-1} + \vT_n)$
		\State $\vH_n \gets \vH_{n-1} + \vT_n$
		\State $\legs_n \gets \bigl\{ \vH_n + \transpose{M_1} \cdots \transpose{M_n} \vec{e}_i \;\big|\; 1 \le i \le 3 \bigr\}$ \Comment{Used for rational planes}
		\EndWhile
		\State \Return $(\body_n, \legs_n)$
	\end{algorithmic}
\end{algorithm}
Regardless of the fallback rule $\algoX$ or the vector $\vec{v}$, the recursive doubling exhibits an intrinsic central symmetry, as each patch $\body_n$ is formed by all binary combinations of $\vT_1, \dots, \vT_n$. The following property is a straightforward adaptation of results established for the pure $\algoFS$ algorithm in~\cite{DomenjoudVuillon12,DomenjoudProvencalVuillon16} to the hybrid setting; its proof is left to the reader.

\begin{proposition}[Central Symmetry and Reflection]\label{prop:central-symmetry}
	Setting $\mathbf{H}_n = \sum_{k=1}^n \mathbf{T}_k$, every patch $\body_n$   satisfies $\mathbf{H}_n - \body_n = \body_n$, so that $\body_n = \body_{n-1} \cup (\mathbf{H}_n - \body_{n-1})$ for $n \ge 1$.
\end{proposition}

%\begin{proposition}[Central Symmetry and Reflection Recursion]\label{prop:central-symmetry}
%	Setting $\vH_n = \sum_{k=1}^n \vT_k$, every patch $\body_n$ is centrally symmetric about $\vH_n/2$:
%	\[
%	\vH_n - \body_n = \body_n \qquad (n \ge 0).
%	\]
%	Consequently, the recursive doubling can be expressed as a point reflection:
%	\[
%	\body_n = \body_{n-1} \cup (\vH_n - \body_{n-1}) \qquad (n \ge 1).
%	\]
%\end{proposition}

When the normal vector is rational ($\vec{v} \in \IN^3$ with coprime components), Jamet et al.~\cite{JametLP16} proved that Procedure~\ref{algo:construction} terminates at a finite step $N$ where $\vec{v}_N = \un$. The set $\body_N \cup \legs_N$ (where $\legs_N$ provides the three boundary points spanning the $2$-dimensional period lattice of the plane) then forms a fundamental tile for a discrete plane $\mathcal{P}(\vec{v}, \omega)$ of sub-standard thickness satisfying $\Omega(\vec{v}) \le \omega \le \|\vec{v}\|_1 - 2$.
	
% =============================================================
% 3. Convergence of hybrid continued fractions for totally irrational vectors
% =============================================================
 \section{Convergence to Zero and Connectivity for Totally Irrational Vectors}
\label{sec:convergence}

We answer Questions~1 and~2 positively for every vector in the positive cone:
\[
\Omega_+^3 = \bigl\{ (x,y,z) \in \IR_{>0}^3 \;\big|\; \dim_\IQ(x,y,z) = 3 \bigr\}.
\]
In this setting, the stopping condition $\vec{v}_n = \un$ in Procedure~\ref{algo:construction} is never reached. Instead, the hybrid map $\algoFS_{\algoX}$ ($\algoX \in \{\algoB, \algoS\}$) becomes an infinite dynamical process generating a sequence of vectors $(\vec{v}_n)_{n \ge 0}$ and translation vectors $(\vT_n)_{n \ge 1}$. The patches $(\body_n)_{n \ge 0}$ form an increasing sequence whose union defines the limit set:
\[
\body_\infty = \bigcup_{n \in \IN} \body_n.
\]

While the pure Fully Subtractive algorithm fails to converge to $\zero$ almost everywhere~\cite{FokkinkKraaikampNakada2011}, the hybrid switching rule guarantees convergence to zero for every totally irrational vector.

\begin{theorem}[Convergence to Zero]\label{thm:global_convergence}
	For every initial vector $\vec{v}_0 \in \Omega_+^3$, the sequence $(\vec{v}_n)_{n \ge 0}$ generated by the hybrid map $\algoFS_{\algoX}$ converges to zero, that is $\lim_{n \to \infty} \vec{v}_n = \zero$,
	for both fallback rules $\algoX \in \{\algoS, \algoB\}$ (that is, for both \algoFSB\ and \algoFSS, see Procedure~\ref{algo:construction}).
\end{theorem}

The proof analyzes the subtractive dynamics along the subsequence of fully-friendly vectors when infinitely many such steps occur, and relies on classical results on convergence to zero for pure Brun and Selmer algorithms~\cite{Schweiger2000} otherwise. The complete proof is deferred to Appendix~\ref{app:convergence}.

Remarkably, 2-connectivity holds beyond the hybrid switching rule for any \emph{admissible} reduction sequence from $\{\algoFS, \algoB, \algoS\}$, \textit{i.e.}, preserving strict positivity ($\vec{v}_n \in \IR_{>0}^3$ for all $n$, zero being ruled out by total irrationality). Its proof proceeds by local induction, independently of any periodicity or spectral property.

\begin{theorem}[Universal 2-Connectivity]\label{thm:universal_connectivity}
For every totally irrational vector $\vec{v}_0 \in \Omega_+^3$ and any infinite admissible reduction sequence $(M_n)_{n \ge 1} \subset \{\algoFS, \algoB, \algoS\}$ (periodic or aperiodic), every finite patch $\body_n$ ($n \ge 0$) and the limit set $\body_\infty = \bigcup_{n \in \IN} \body_n$ are $2$-connected.
\end{theorem}

\begin{proof}[Sketch of proof]
	Set $W_n := \transpose{(M_n \cdots M_1)} = \transpose{M_1}\cdots\transpose{M_n}$ for $n \ge 1$ and $W_0 := I_3$. Since $\transpose{M_n}\vec{e}_{\delta_n} = \vec{e}_{\delta_n}$ for every admissible matrix $M_n$, we have $\vT_n = W_{n-1}\transpose{M_n}\vec{e}_{\delta_n} = W_{n-1}\vec{e}_{\delta_n}$.
	\begin{enumerate}
		\item \textbf{Boundary invariant:} $\forall n \ge 0, j \in \{1,2,3\}, \vH_n + W_n \vec{e}_j - \vec{e}_j \in \body_n$ (holds at $n=0$ since $\zero \in \body_0$). At step $n \ge 1$, $\vH_n + W_n\vec{e}_j - \vec{e}_j$ equals $(\vH_{n-1} + W_{n-1}\vec{e}_j - \vec{e}_j) + \vT_n \in \body_n$ if $\transpose{M_n}\vec{e}_j = \vec{e}_j$, and $\vH_{n-1} + W_{n-1}\vec{e}_j - \vec{e}_j \in \body_{n-1} \subset \body_n$ if $\transpose{M_n}\vec{e}_j = \vec{e}_j - \vec{e}_{\delta_n}$ (using $\vT_n = W_{n-1}\vec{e}_{\delta_n}$).
		
		\item \textbf{Interface 2-adjacency:} At step $n \ge 1$, setting $j = \delta_n$ in the invariant at rank $n-1$ yields $\vec{p} = \vH_{n-1} + \vT_n - \vec{e}_{\delta_n} \in \body_{n-1}$, while $\vec{q} = \vH_{n-1} + \vT_n \in \body_{n-1} + \vT_n$ (as $\vH_{n-1} \in \body_{n-1}$ by Proposition~\ref{prop:central-symmetry}) with $\|\vec{q} - \vec{p}\|_1 = \|\vec{e}_{\delta_n}\|_1 = 1$. Since $\body_0 = \{\zero\}$ is $2$-connected, induction shows every $\body_n$ is $2$-connected.
		
		\item \textbf{Limit set:} Since $\body_n \subset \body_{n+1}$, any $\vec{x}, \vec{y} \in \body_\infty$ belong to some $2$-connected patch $\body_N$, making $\body_\infty$ $2$-connected. \qed
	\end{enumerate}
\end{proof}

\section{The favorable case: totality and connectivity on a periodic orbit}
\label{sec:favorable-orbit}
We first analyze a concrete period-$6$ orbit under the hybrid $\algoFSB$ dynamics. Its periodicity provides a self-similar setting in which the stable and unstable spectral subspaces of the period matrix can be used to study the geometry of $\body_\infty$.

The six transition matrices are
\[
M_1=\MFS_1,\ M_2=\MB_{231},\ M_3=\MFS_2,\ M_4=\MB_{312},\ M_5=\MFS_3,\ M_6=\MB_{123}.
\]
Hence the period matrix is
\[
\bfM_{\mathcal P}=M_6M_5M_4M_3M_2M_1=
\begin{psmallmatrix}
\phantom{-}3 & \phantom{-}0 &-2\\
-4 & \phantom{-}3 & \phantom{-}0\\
\phantom{-}4 & -4 & \phantom{-}1\end{psmallmatrix},
\qquad\det\bfM_{\mathcal P}=1.
\]
%To study the geometric and topological properties of the limit set $\body_\infty$, we examine a periodic orbit under the hybrid $\algoFSB$ dynamics. Periodicity provides a self-similar setting where spectral tools—namely contracting and expanding eigenspaces—can be applied directly.

This period-$6$ cycle is chosen for concreteness: it is a natural example obtained by systematically alternating $\algoFS$ steps and Brun ($\algoB$) reductions with a balanced circular permutation of coordinates. Many other admissible cycles of various lengths can be analyzed in the same way.

The characteristic polynomial of $\bfM_{\mathcal{P}}$ is $P(X) = X^3 - 7X^2 + 23X - 1$. It has a unique real contracting eigenvalue $\alpha \approx 0.044066 \in (0,1)$, with associated positive eigenvector
\[
\vec{v}_0 = \transpose{\left( \frac{2}{3-\alpha} \ \frac{8}{(3-\alpha)^2} \ 1 \right)} \approx \transpose{(0.676605 \ 0.915589 \ 1.000000)} \in \Omega_+^3,
\]
and a pair of complex conjugate expanding eigenvalues $\lambda, \bar\lambda$ satisfying $|\lambda| = \alpha^{-1/2} \approx 4.763768 > 1$.

\paragraph{Asymptotic thickness.}
Let $W = \transpose{\bfM_{\mathcal{P}}}$. For any $\vec{x} \in \IR^3$, the value $h(\vec{x}) = \langle \vec{x}, \vec{v}_0 \rangle$ is called the \emph{height} of $\vec{x}$ with respect to $\vec{v}_0$. At each step $k$, translating $\body_{k-1}$ along $\vT_k$ increases the height of every point by $\omega_k = h(\vT_k) = \langle \vT_k, \vec{v}_0 \rangle$.

\begin{figure}[!ht]
	\centering
	\resizebox{0.88\textwidth}{!}{%
		\begin{tikzpicture}[
			isom/.style={x={(-0.30cm,-0.17cm)}, y={(0.30cm,-0.17cm)}, z={(0.0cm,0.35cm)}},
			every node/.style={font=\small}
			]
			
			% Macro cube voxel ombré compact
			\def\vox[#1](#2,#3,#4){
				\begin{scope}[shift={(#2,#3,#4)}]
					\filldraw[fill=#1!80!white, draw=black!70, line width=0.2pt] 
					(-0.35,-0.35,0.35) -- (0.35,-0.35,0.35) -- (0.35,0.35,0.35) -- (-0.35,0.35,0.35) -- cycle;
					\filldraw[fill=#1!95!black, draw=black!70, line width=0.2pt] 
					(0.35,-0.35,-0.35) -- (0.35,0.35,-0.35) -- (0.35,0.35,0.35) -- (0.35,-0.35,0.35) -- cycle;
					\filldraw[fill=#1!65!black, draw=black!70, line width=0.2pt] 
					(-0.35,0.35,-0.35) -- (0.35,0.35,-0.35) -- (0.35,0.35,0.35) -- (-0.35,0.35,0.35) -- cycle;
				\end{scope}
			}
			
			% =========================================================================
			% LIGNE 1 : n = 0, n = 1, n = 2
			% =========================================================================
			% n = 0
			\node[anchor=north east, align=left] at (2.4, 0.4) {
				$\vec{v}_0 \approx \transpose{(0.68\, 0.92\, 1.00)}$ \\   
				$\vH_0 = (0, 0, 0)$
			};
			\begin{scope}[shift={(0.08\textwidth, -2.4)}, isom]
				\draw[gray!50, thin, ->] (-0.5,0,0) -- (1.8,0,0) node[below left]{$\vec{e}_1$};       
				\draw[gray!50, thin, ->] (0,-0.5,0) -- (0,1.8,0) node[below right]{$\vec{e}_2$};       
				\draw[gray!50, thin, ->] (0,0,-0.5) -- (0,0,1.8) node[above]{$\vec{e}_3$};       
				\vox[gray](0,0,0);
			\end{scope}
			
			% n = 1
			\node[anchor=north east, align=left] at (6.8, 0.4) {
				$M_1 = \MFS_1$ \\     
				$\vec{v}_1 \approx \transpose{(0.68\, 0.24\, 0.32)}$ \\     
				$\vT_1 = (1, 0, 0)$ \\     
				$\vH_1 = (1, 0, 0)$
			};
			\begin{scope}[shift={(0.46\textwidth, -2.4)}, isom]
				\draw[gray!50, thin, ->] (-0.5,0,0) -- (2.0,0,0) node[below left]{$\vec{e}_1$};       
				\draw[gray!50, thin, ->] (0,-0.5,0) -- (0,2.0,0) node[below right]{$\vec{e}_2$};       
				\draw[gray!50, thin, ->] (0,0,-0.5) -- (0,0,1.8) node[above]{$\vec{e}_3$};       
				\vox[oldpts](0,0,0);
				\vox[newpts](1,0,0);
			\end{scope}
			
			% n = 2
			\node[anchor=north east, align=left] at (11.0, 0.4) {
				$M_2 = \MB_{231}$ \\     
				$\vec{v}_2 \approx \transpose{(0.35\, 0.24\, 0.32)}$ \\     
				$\vT_2 = (-1, 0, 1)$ \\     
				$\vH_2 = (0, 0, 1)$
			};
			\begin{scope}[shift={(0.80\textwidth, -2.4)}, isom]
				\draw[gray!50, thin, ->] (-1.2,0,0) -- (2.0,0,0) node[below left]{$\vec{e}_1$};       
				\draw[gray!50, thin, ->] (0,-0.5,0) -- (0,2.0,0) node[below right]{$\vec{e}_2$};       
				\draw[gray!50, thin, ->] (0,0,-0.5) -- (0,0,2.0) node[above]{$\vec{e}_3$};       
				\vox[newpts](-1,0,1);
				\vox[oldpts](0,0,0);
				\vox[newpts](0,0,1);
				\vox[oldpts](1,0,0);
			\end{scope}
			
			% =========================================================================
			% LIGNE 2 : n = 3, n = 4, n = 5
			% =========================================================================
			% n = 3
			\node[anchor=north east, align=left] at (2.4, -3.0) {
				$M_3 = \MFS_2$ \\     
				$\vec{v}_3 \approx \transpose{(0.11\, 0.24\, 0.08)}$ \\     
				$\vT_3 = (-1, 1, 0)$ \\     
				$\vH_3 = (-1, 1, 1)$
			};
			\begin{scope}[shift={(0.08\textwidth, -6)}, isom]
				\draw[gray!50, thin, ->] (-2.2,0,0) -- (1.8,0,0) node[below left]{$\vec{e}_1$};       
				\draw[gray!50, thin, ->] (0,-0.5,0) -- (0,1.8,0) node[below right]{$\vec{e}_2$};       
				\draw[gray!50, thin, ->] (0,0,-0.5) -- (0,0,1.8) node[above]{$\vec{e}_3$};       
				\vox[newpts](-2,1,1);
				\vox[newpts](-1,1,0);
				\vox[oldpts](-1,0,1);
				\vox[oldpts](0,0,0);
				\vox[newpts](-1,1,1);
				\vox[newpts](0,1,0);
				\vox[oldpts](0,0,1);
				\vox[oldpts](1,0,0);
			\end{scope}
			
			% n = 4
			\node[anchor=north east, align=left] at (6.8, -3.0) {
				$M_4 = \MB_{312}$ \\     
				$\vec{v}_4 \approx \transpose{(0.11\, 0.12\, 0.08)}$ \\     
				$\vT_4 = (3, -1, -1)$ \\     
				$\vH_4 = (2, 0, 0)$
			};
			\begin{scope}[shift={(0.46\textwidth, -6)}, isom]
				\draw[gray!50, thin, ->] (-2.0,0,0) -- (4.2,0,0) node[below left]{$\vec{e}_1$};       
				\draw[gray!50, thin, ->] (0,-1.2,0) -- (0,1.8,0) node[below right]{$\vec{e}_2$};       
				\draw[gray!50, thin, ->] (0,0,-1.2) -- (0,0,1.8) node[above]{$\vec{e}_3$};       
				\vox[oldpts](-2,1,1);
				\vox[oldpts](-1,1,0);
				\vox[oldpts](-1,0,1);
				\vox[oldpts](0,0,0);
				\vox[newpts](2,0,-1);
				\vox[newpts](3,-1,-1);
				\vox[newpts](2,-1,0);
				\vox[oldpts](-1,1,1);
				\vox[oldpts](0,1,0);
				\vox[oldpts](0,0,1);
				\vox[commonpts](1,0,0);
				\vox[newpts](3,0,-1);
				\vox[newpts](4,-1,-1);
				\vox[newpts](3,-1,0);
				\vox[newpts](2,0,0);
			\end{scope}
			
			% n = 5
			\node[anchor=north east, align=left] at (11.0, -3.0) {
				$M_5 = \MFS_3$ \\     
				$\vec{v}_5 \approx \transpose{(0.03\, 0.04\, 0.08)}$ \\     
				$\vT_5 = (0, -1, 1)$ \\     
				$\vH_5 = (2, -1, 1)$
			};
			\begin{scope}[shift={(0.80\textwidth, -6.0)}, isom]
				\draw[gray!50, thin, ->] (-2.0,0,0) -- (4.2,0,0) node[below left]{$\vec{e}_1$};       
				\draw[gray!50, thin, ->] (0,-1.8,0) -- (0,1.8,0) node[below right]{$\vec{e}_2$};       
				\draw[gray!50, thin, ->] (0,0,-1.2) -- (0,0,2.5) node[above]{$\vec{e}_3$};       
				\vox[newpts](-2,0,2);
				\vox[newpts](-1,-1,2);
				\vox[oldpts](-2,1,1);
				\vox[commonpts](-1,0,1);
				\vox[newpts](0,-1,1);
				\vox[oldpts](-1,1,0);
				\vox[oldpts](0,0,0);
				\vox[newpts](-1,0,2);
				\vox[newpts](0,-1,2);
				\vox[oldpts](2,0,-1);
				\vox[oldpts](3,-1,-1);
				\vox[newpts](3,-2,0);
				\vox[commonpts](2,-1,0);
				\vox[oldpts](-1,1,1);
				\vox[oldpts](0,1,0);
				\vox[newpts](1,-1,1);
				\vox[newpts](2,-2,1);
				\vox[commonpts](0,0,1);
				\vox[oldpts](1,0,0);
				\vox[oldpts](3,0,-1);
				\vox[oldpts](4,-1,-1);
				\vox[newpts](4,-2,0);
				\vox[commonpts](3,-1,0);
				\vox[oldpts](2,0,0);
				\vox[newpts](2,-1,1);
				\vox[newpts](3,-2,1);
			\end{scope}
	\end{tikzpicture}}
	\caption{First five doubling steps of the period-$6$ construction, viewed along $(1,1,1)$. Yellow cubes represent $\body_{n-1}$, blue cubes represent $\body_{n-1}+\vT_n$, and green cubes belong to their intersection.}\label{fig:construction_fsb}
\end{figure}
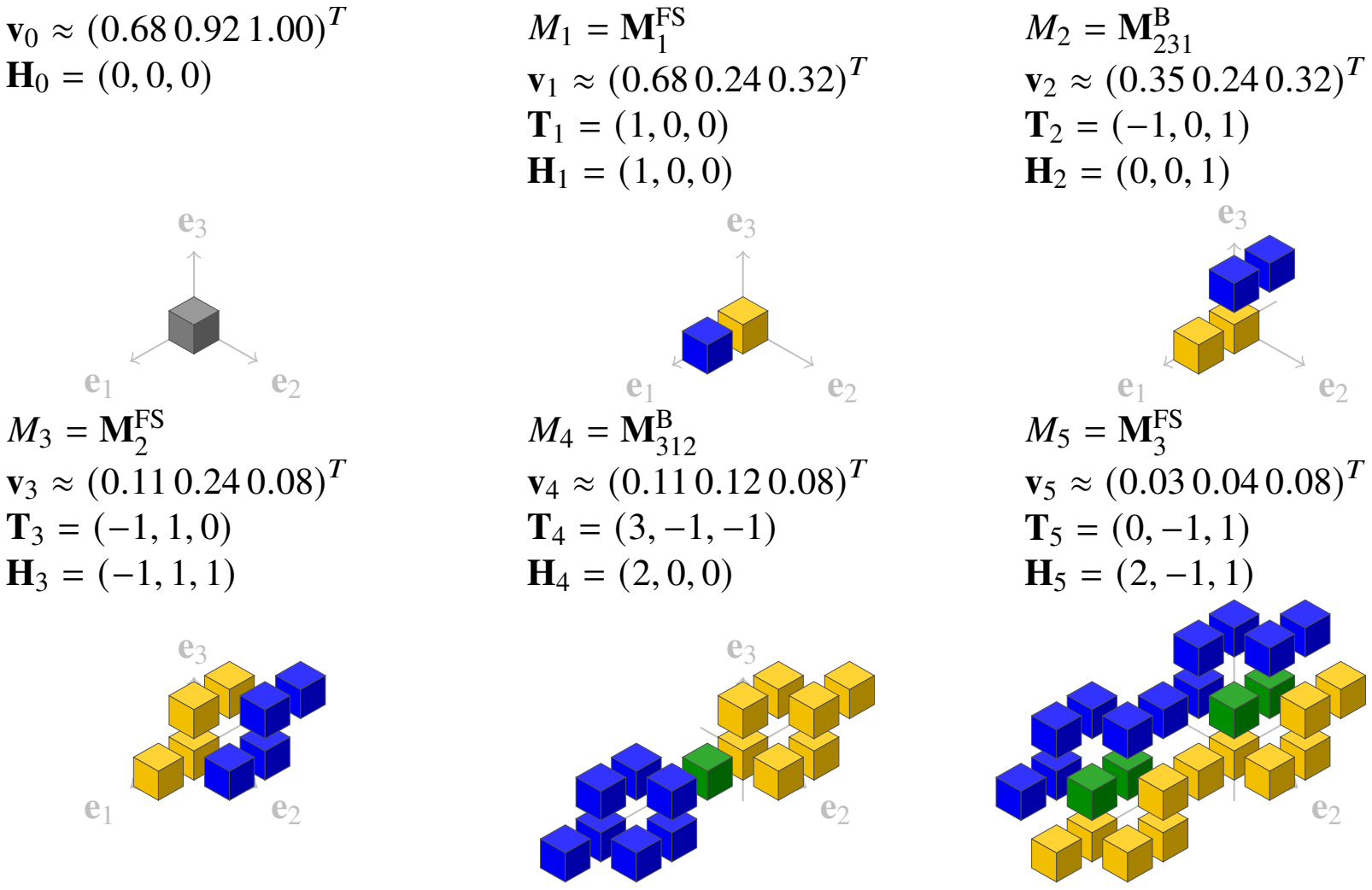

The pivot sequence for the period is $(\delta_1, \dots, \delta_6) = (1, 3, 2, 1, 3, 2)$, producing the translation vectors
\[
\begin{aligned}
	\vT_1 &= \transpose{(1\,\, 0\,\, 0)}, & \vT_2 &= \transpose{({-1}\,\, 0\,\, 1)}, & \vT_3 &= \transpose{({-1}\,\, 1\,\, 0)}, \\
	\vT_4 &= \transpose{(3\,\, {-1}\,\, {-1})}, & \vT_5 &= \transpose{(0\,\, {-1}\,\, 1)}, & \vT_6 &= \transpose{(-4\,\, 3\,\, 0)}.
\end{aligned}
\]
By periodicity, $\vT_{6m+r} = W^m \vT_r$ and $\omega_{6m+r} = \alpha^m \omega_r$ for $r \in \{1,\dots,6\}$ and $m \ge 0$. The cumulative thickness at the limit is the sum of the geometric series
\[
\omega_\infty = \sum_{n=1}^\infty \omega_n = \frac{S_{\mathcal{P}}}{1-\alpha} = \frac{\alpha^2 - 6\alpha + 25}{16} \approx 1.546097,
\]
where $S_{\mathcal{P}} = \sum_{r=1}^6 \omega_r \approx 1.477967$. Figure~\ref{fig:construction_fsb} illustrates the first five doubling steps.

By construction, every point $\vec{x} \in \body_\infty$ is a finite sum of translation vectors $\vT_k$, so its height satisfies $0 \le h(\vec{x}) < \omega_\infty$. This immediately yields the inclusion $\body_\infty \subseteq \mathcal{P}(\vec{v}_0, \omega_\infty)$. To establish the reverse inclusion (totality), we introduce a backward pre-image operator.

Let $D = \bigl\{ \sum_{k=1}^6 \varepsilon_k \vT_k \;\big|\; \varepsilon \in \{0,1\}^6 \bigr\}$ denote the set of \emph{digits} formed by the period translations (yielding $48$ distinct vectors out of the $2^6 = 64$ binary combinations, see Table \ref{tab:heights48}, Appendix~\ref{app:heights}). For any $\vec{x} \in \mathcal{P}(\vec{v}_0, \omega_\infty)$, the backward pre-image operator is defined by
\[
\Psi(\vec{x}) = \bigl\{ W^{-1}(\vec{x} - \vec{d}) \;\big|\; \vec{d} \in D \bigr\} \cap \mathcal{P}(\vec{v}_0, \omega_\infty).
\]
\begin{lemma}\label{lem:covering-confinement}
	For every $\vec{x} \in \mathcal{P}(\vec{v}_0, \omega_\infty)$, $\Psi(\vec{x}) \ne \emptyset$. Moreover, any sequence $(\vec{x}_k)_{k \ge 0}$ satisfying $\vec{x}_k \in \Psi(\vec{x}_{k-1})$ is eventually confined to a finite set $S \subset \IZ^3$ of $14$ points.
\end{lemma}

\begin{proof}
	\textbf{Step 1: Covering and non-emptiness of $\Psi(\vec{x})$.} Let $\vec{x} \in \mathcal{P}(\vec{v}_0, \omega_\infty)$ and $\vec{d} \in D$. Since $\vec{v}_0$ is an eigenvector of $\bfM_{\mathcal{P}}$ associated with $\alpha$, we have $\transpose{W}\vec{v}_0 = \bfM_{\mathcal{P}}\vec{v}_0 = \alpha \vec{v}_0$, and hence $h(W^{-1}\vec{z}) = \alpha^{-1} h(\vec{z})$ for all $\vec{z} \in \IR^3$. As $W \in SL_3(\IZ)$, the point $W^{-1}(\vec{x} - \vec{d})$ is a lattice point; it belongs to $\mathcal{P}(\vec{v}_0, \omega_\infty)$ if and only if
	\[
	0 \leq \alpha^{-1}\big(h(\vec{x}) - h(\vec{d})\big) < \omega_\infty \iff h(\vec{x}) \in I_{\vec{d}} := \left[\,h(\vec{d}),\, h(\vec{d}) + \alpha\omega_\infty\,\right).
	\]
	Each interval $I_{\vec{d}}$ has constant length $\alpha\omega_\infty \approx 0.068130$. Sorting the $48$ distinct heights $0 = h_0 < h_1 < \dots < h_{47} = S_{\mathcal{P}}$ (listed with their consecutive gaps in Table 2, Appendix B), the consecutive gaps satisfy
	\[
	\Delta_{\max} = \max_{0 \le i \le 46} (h_{i+1} - h_i) = \omega_5 - \omega_6 = \alpha \approx 0.044066.
	\]
	Since $\Delta_{\max} < \alpha\omega_\infty$, every pair of consecutive intervals overlaps. Moreover, $h_0 = 0$ and $h_{47} + \alpha\omega_\infty = S_{\mathcal{P}} + \alpha\omega_\infty = \omega_\infty$. Therefore the intervals cover the whole height range:
	\[
	\bigcup_{\vec{d} \in D} I_{\vec{d}} = [0, \omega_\infty).
	\]
	Thus, for every $\vec{x} \in \mathcal{P}(\vec{v}_0, \omega_\infty)$, there exists $\vec{d} \in D$ such that $h(\vec{x}) \in I_{\vec{d}}$, which proves $\Psi(\vec{x}) \neq \emptyset$.
	
\noindent\textbf{Step 2: Contraction on the unstable plane $E^u(W)$.} Let $E^u(W) \subset \IR^3$ be the \emph{unstable} plane of $W$ (expanded by $W$ and contracted by $W^{-1}$ since $|\lambda|=|\bar{\lambda}|>1$, whereas $W$ contracts its \emph{stable} eigenline for $\alpha < 1$). By left--right orthogonality with the left eigenvector $\vec{v}_0$ of $W$ for $\alpha$, $E^u(W) \subseteq \vec{v}_0^\perp$, hence $E^u(W) = \vec{v}_0^\perp = \ker h$ by dimension. Since $W^{-1}|_{E^u(W)}$ has eigenvalues of modulus $c = |\lambda|^{-1} = \alpha^{1/2} \approx 0.2099 < 1$, in the real basis $(\operatorname{Re}\vec{u}, \operatorname{Im}\vec{u})$ of a $\lambda$-eigenvector $\vec{u}$ it acts as a rotation scaled by $c$; the Euclidean inner-product norm $\|\cdot\|_{\mathrm{ad}}$ in this basis satisfies
\begin{equation}\label{eq:adapted-norm}
	\|W^{-1}\vec{z}\|_{\mathrm{ad}} = c \, \|\vec{z}\|_{\mathrm{ad}} \qquad (\vec{z} \in E^u(W)).
\end{equation}
	
\noindent\textbf{Step 3: Confinement to $V$ and finiteness of $S$.} Let $E^s(W) = \IR\vec{w}_0$ be the stable eigenline of $W$ for $\alpha$, so $\IR^3 = E^s(W) \oplus E^u(W)$. Since $W$ is non-symmetric, its right eigenvector $\vec{w}_0 = \transpose{\bigl(\frac{1-\alpha}{2}, \frac{4}{3-\alpha}, 1\bigr)} \approx \transpose{(0.478\ 1.353\ 1.000)}$ is not collinear with its left eigenvector $\vec{v}_0 \approx \transpose{(0.677\ 0.916\ 1.000)}$; hence $E^s(W)$ is not orthogonal to $E^u(W) = \vec{v}_0^\perp$, and the projections $\pi_s : \IR^3 \to E^s(W)$ and $\pi_u : \IR^3 \to E^u(W)$ are \emph{oblique}.

If $\vec{d}_k \in D$ is chosen at step $k$, $\vec{x}_k = W^{-1}(\vec{x}_{k-1} - \vec{d}_k)$ satisfies $\pi_u(\vec{x}_k) = W^{-1}\pi_u(\vec{x}_{k-1}) - W^{-1}\pi_u(\vec{d}_k)$ by $W$-invariance. Setting $C := \max_{\vec{d}\in D} \|W^{-1}\pi_u(\vec{d})\|_{\mathrm{ad}}$, Eq.~\eqref{eq:adapted-norm} yields $\|\pi_u(\vec{x}_k)\|_{\mathrm{ad}} \le c\|\pi_u(\vec{x}_{k-1})\|_{\mathrm{ad}} + C$, so $\limsup_{k\to\infty}\|\pi_u(\vec{x}_k)\|_{\mathrm{ad}} \le \frac{C}{1-c} \approx 2.2384$. Thus, for $k \ge K$, $\vec{x}_k$ lies in $V = \{\vec{z} \in \IR^3 \mid h(\vec{z}) \in [0, \omega_\infty),\, \|\pi_u(\vec{z})\|_{\mathrm{ad}} \le \frac{C}{1-c} + 1\}$. Since $E^s(W)$ is transverse to $E^u(W) = \ker h$, the height constraint $h(\vec{z}) \in [0, \omega_\infty)$ and the bound on $\pi_u(\vec{z})$ make $V$ a bounded oblique cylinder; enumerating $V \cap \IZ^3$ yields $|S| = 14$ points. \qed
\end{proof}

\paragraph{Explicit confinement set and one-step absorption.}
Evaluating the confinement radius $R_u = \frac{C}{1-c} \approx 2.2384$ and taking a safety margin of $1$, the domain $V = \{ \vec{z} \in \IR^3 \mid h(\vec{z}) \in [0, \omega_\infty), \, \|\pi_u(\vec{z})\|_{\mathrm{ad}} \le R_u + 1 \}$ forms a compact elliptic cylinder. Enclosing $V$ within the integer bounding box $[-3,3] \times [-3,3] \times [-2,2]$ and filtering out the points outside $V$ reveals exactly $|S| = 14$ integer points:
\[
\begin{aligned}
	S  = & V \cap \IZ^3 \\
	= & \bigl\{ (0,0,0), \, (0,-1,1), \, (-1,1,0), \, (-1,0,1), \, (2,0,-1), \, (2,-1,0), \, (-2,1,1), \\
	& (1,0,0), \, (0,1,0), \, (0,0,1), \, (-1,2,0), \, (-1,1,1), \, (2,0,0), \, (-2,2,1) \bigr\}.
\end{aligned}
\]
Direct verification confirms that $S \subset D$, meaning that every point of $S$ is itself a period digit. Table~\ref{tab:S-codes} lists each point $\vec{x} \in S$ together with its height $h(\vec{x})$ and its generating binary code(s) $\varepsilon \in \{0,1\}^6$.
\begin{table}[!h]
	\centering
	\caption{Correspondence between the 14 integer points of $S = V \cap \IZ^3$, their height $h(\vec{x})$, and their associated binary code(s) $\varepsilon \in \{0,1\}^6$.}\label{tab:S-codes}
	\scriptsize
	\setlength{\tabcolsep}{3.5pt}
	\begin{tabular}{ccc|ccc|ccc}
		\hline
		$\vec{x} \in S$ & $h(\vec{x})$ & Code(s) $\varepsilon$ & $\vec{x} \in S$ & $h(\vec{x})$ & Code(s) $\varepsilon$ & $\vec{x} \in S$ & $h(\vec{x})$ & Code(s) $\varepsilon$ \\ \hline
		$(0,0,0)$   & 0.0000 & 000000          & $(2,-1,0)$  & 0.4376 & 001110, 010100 & $(-1,2,0)$  & 1.1546 & 101111, 110101 \\
		$(0,-1,1)$  & 0.0844 & 000010          & $(-2,1,1)$  & 0.5624 & 010111, 011000 & $(-1,1,1)$  & 1.2390 & 110111, 111000 \\
		$(-1,1,0)$  & 0.2390 & 000111, 001000  & $(1,0,0)$   & 0.6766 & 011100, 100000 & $(2,0,0)$   & 1.3532 & 111100         \\
		$(-1,0,1)$  & 0.3234 & 001010, 010000  & $(0,1,0)$   & 0.9156 & 100111, 101000 & $(-2,2,1)$  & 1.4780 & 111111         \\
		$(2,0,-1)$  & 0.3532 & 001100          & $(0,0,1)$   & 1.0000 & 101010, 110000 &             &        &                \\ \hline
	\end{tabular}
\end{table}
Because every point of $S$ is an admissible digit, the backward dynamics can reach the origin immediately upon entering $S$.
\begin{proposition}[One-Step Absorption into the Origin]\label{prop:absorption}
	For every $\vec{x} \in S$, we have $\zero \in \Psi(\vec{x})$. Consequently, for every point $\vec{x}_0 \in \mathcal{P}(\vec{v}_0, \omega_\infty)$, there exists a backward trajectory $(\vec{x}_k)_{k \ge 0}$ reaching the origin in finitely many steps: $\vec{x}_N = \zero$ for some $N \in \IN$.
\end{proposition}

\begin{proof}
	By Lemma~\ref{lem:covering-confinement}, any backward sequence $(\vec{x}_k)_{k \ge 0}$ initialized at $\vec{x}_0$ enters the domain $V$ at some step $K$, so that $\vec{x}_K \in S = V \cap \IZ^3$.  As shown in Table~\ref{tab:S-codes}, every point of $S$ is itself a period digit ($S \subset D$). Thus, choosing $\vec{d} = \vec{x}_K \in D$ as the next digit yields
	\[
	W^{-1}(\vec{x}_K - \vec{d}) = W^{-1}\zero = \zero.
	\]
	Since $h(\zero) = 0 \in [0, \omega_\infty)$, the origin belongs to $\mathcal{P}(\vec{v}_0, \omega_\infty)$, ensuring that $\zero \in \Psi(\vec{x}_K)$. Setting $N = K + 1$ and $\vec{x}_N = \zero$ completes the proof. \qed
\end{proof}

Together with the 2-connectivity (Theorem~\ref{thm:universal_connectivity}) and the one-step absorption (Proposition~\ref{prop:absorption}), we obtain the main result for this periodic orbit.
\begin{theorem}[Totality, Connectivity, and Substandard Thickness]\label{thm:main-complex}
	For the periodic $\algoFSB$ orbit defined by $\bfM_{\mathcal{P}} = \begin{psmallmatrix}\phantom{-}3 & \phantom{-}0 & -2 \\ -4 & \phantom{-}3 & \phantom{-}0 \\ \phantom{-}4 & -4 & \phantom{-}1\end{psmallmatrix}$ (with eigenvector $\vec{v}_0$ and $\omega_\infty \approx 1.546097$):
	\begin{enumerate}
		\item \textbf{Totality:} The limit set coincides with the arithmetic discrete plane: $\body_\infty = \mathcal{P}(\vec{v}_0, \omega_\infty)$.
		\item \textbf{Connectivity:} Every finite patch $\body_n$ is $2$-connected; hence $\mathcal{P}(\vec{v}_0, \omega_\infty)$ is $2$-connected.
		\item \textbf{Substandard thickness:} The asymptotic thickness satisfies
		\[
		\Omega(\vec{v}_0) \le \omega_\infty = \|\vec{v}_0\|_1 - \sum_{k \in \mathcal{I}_{\textup{FS}}} \omega_k < \|\vec{v}_0\|_1,
		\]
		where $\mathcal{I}_{\textup{FS}} = \{ 6m+r \mid m \ge 0, \, r \in \{1, 3, 5\} \}$ indexes the $\algoFS$ steps.
	\end{enumerate}
\end{theorem}

\begin{proof}
\textbf{1. Totality:} Let $\vec{x}_0 \in \mathcal{P}(\vec{v}_0, \omega_\infty)$. By Proposition~\ref{prop:absorption}, a backward trajectory reaches $\vec{x}_N = \zero$. Iterating $\vec{x}_{k-1} = W\vec{x}_k + \vec{d}_k$ yields $\vec{x}_0 = \sum_{m=1}^{6N} \varepsilon_m \vT_m \in \body_{6N}$ ($\varepsilon_m \in \{0,1\}$), hence $\vec{x}_0 \in \body_\infty$. Thus $\mathcal{P}(\vec{v}_0, \omega_\infty) \subseteq \body_\infty$, yielding equality.
	
\textbf{2. Connectivity:} Follows directly from Theorem~\ref{thm:universal_connectivity}.
	
	\textbf{3. Substandard thickness:} Each Brun step satisfies $\|\vec{v}_{k-1}\|_1 - \|\vec{v}_k\|_1 = \omega_k$, while each FS step satisfies $\|\vec{v}_{k-1}\|_1 - \|\vec{v}_k\|_1 = 2\omega_k$. Telescoping over $k \ge 1$ with $\lim_{N\to\infty} \|\vec{v}_N\|_1 = 0$ (Theorem~\ref{thm:global_convergence}) yields $\omega_\infty = \|\vec{v}_0\|_1 - \sum_{k \in I_{\text{FS}}} \omega_k < \|\vec{v}_0\|_1$. By 2-connectivity, $\Omega(\vec{v}_0) \le \omega_\infty$. \qed
\end{proof}

\begin{remark}[Numerical comparison]
	For this vector, $\|\vec{v}_0\|_1 \approx 2.592194$ and $\omega_\infty \approx 1.546097$. The connecting thickness computed via the ordered $\algoFS$ algorithm~\cite{DomenjoudProvencalVuillon14} is $\Omega(\vec{v}_0) \approx 1.353210$.
     Thus the asymptotic thickness is approximately $40.4\%$ thinner than the standard thickness, while the plane remains $2$-connected.
    %The hybrid construction produces a discrete plane that $40\%$ thinner than the standard plane while remaining provably $2$-connected.
\end{remark}

% =============================================================
% 5. THE UNFAVORABLE CASE: FAILURE OF TOTALITY
% =============================================================
\section{A counterexample: failure of totality on a periodic orbit}
\label{sec:counterexample}

In Section~\ref{sec:favorable-orbit}, totality held, in particular, because the expanding eigenvalues $(\lambda, \bar\lambda)$ were complex conjugate: the inverse map $W^{-1}$ combined a planar rotation with a uniform contraction, preventing backward trajectories from being confined away from the origin. A natural question arises: \emph{does $\body_\infty = \mathcal{P}(\vec{v}_0, \omega_\infty)$ always hold for every totally irrational periodic orbit?}

%When the two expanding eigenvalues are real and distinct, the behavior changes completely: $W^{-1}$ contracts the unstable plane along two fixed eigen-axes without any rotation. We show that in the absence of rotation, totality can fail strictly due to the existence of a stationary backward orbit. 

Consider the period-$4$ hybrid cycle $M_1 = \MFS_1, M_2 = \MB_{231}, M_3 = \MFS_2, M_4 = \MB_{132}$, which yields the period transition matrix
\[
\bfM_{\mathcal{P}} = \MB_{132} \MFS_2 \MB_{231} \MFS_1 =
\begin{psmallmatrix} 
	\phantom{-}3 & -1 & -1 \\ 
	-1 & \phantom{-}2 & -1 \\ 
	\phantom{-}0 & -1 & \phantom{-}1 
\end{psmallmatrix}, \qquad \det \bfM_{\mathcal{P}} = 1.
\]
Its characteristic polynomial $P(X) = X^3 - 6X^2 + 9X - 1$ is irreducible over $\IQ$ and has three real roots: $\alpha = 2 - 2\cos\frac{\pi}{9} \approx 0.1206 \in (0,1)$, $\beta_1 = 2 + 2\sin\frac{\pi}{18} \approx 2.3473$, and $\beta_2 = 2 + 2\cos\frac{2\pi}{9} \approx 3.5321$. The contracting root $\alpha$ admits the totally irrational eigenvector $\vec{v}_0 = \transpose{(\alpha^2 - 3\alpha + 1, \, 1 - \alpha, \, 1)} \approx \transpose{(0.65\ 0.88\ 1.00)} \in \Omega_+^3$. The period translation vectors are $\vT_1 = \transpose{(1\ 0\ 0)}$, $\vT_2 = \transpose{(-1\ 0\ 1)}$, $\vT_3 = \transpose{(-1\ 1\ 0)}$, and $\vT_4 = \transpose{(0\ -1\ 1)}$, yielding the total thickness $\omega_\infty = \alpha^2 - 4\alpha + 2 = 2\cos\frac{2\pi}{9} \approx 1.5321$.

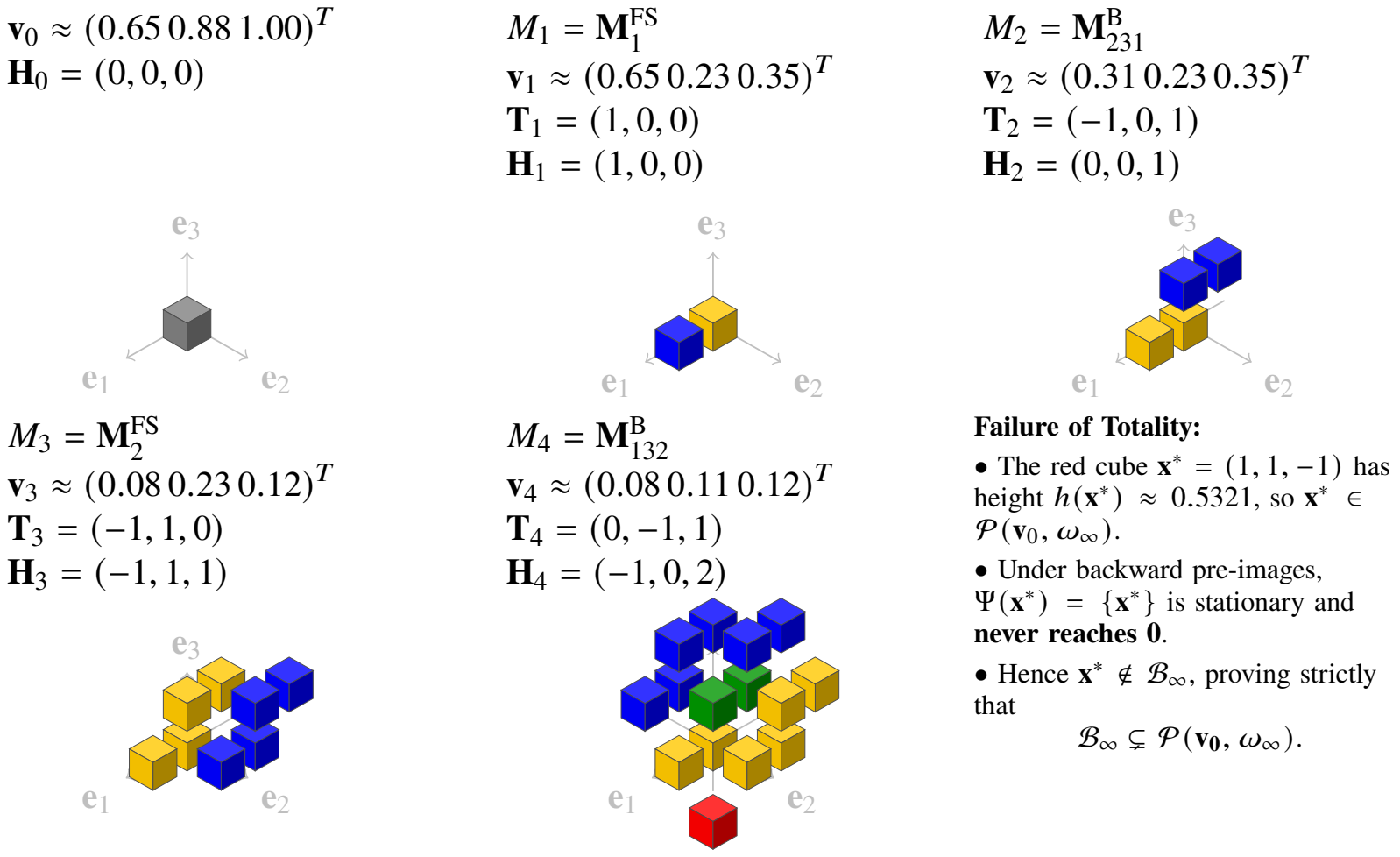
\begin{figure}[!ht]
	\centering
	\resizebox{0.88\textwidth}{!}{%
		\begin{tikzpicture}[
			isom/.style={x={(-0.30cm,-0.17cm)}, y={(0.30cm,-0.17cm)}, z={(0.0cm,0.35cm)}},
			every node/.style={font=\small}
			]
			
			% Macro cube voxel ombré compact
			\def\vox[#1](#2,#3,#4){
				\begin{scope}[shift={(#2,#3,#4)}]
					\filldraw[fill=#1!80!white, draw=black!70, line width=0.2pt] 
					(-0.35,-0.35,0.35) -- (0.35,-0.35,0.35) -- (0.35,0.35,0.35) -- (-0.35,0.35,0.35) -- cycle;
					\filldraw[fill=#1!95!black, draw=black!70, line width=0.2pt] 
					(0.35,-0.35,-0.35) -- (0.35,0.35,-0.35) -- (0.35,0.35,0.35) -- (0.35,-0.35,0.35) -- cycle;
					\filldraw[fill=#1!65!black, draw=black!70, line width=0.2pt] 
					(-0.35,0.35,-0.35) -- (0.35,0.35,-0.35) -- (0.35,0.35,0.35) -- (-0.35,0.35,0.35) -- cycle;
				\end{scope}
			}
			
			% =========================================================================
			% LIGNE 1 : n = 0, n = 1, n = 2
			% =========================================================================
			% n = 0
			\node[anchor=north east, align=left] at (2.4, 0.4) {
				$\vec{v}_0 \approx \transpose{(0.65\, 0.88\, 1.00)}$ \\   
				$\vH_0 = (0, 0, 0)$
			};
			\begin{scope}[shift={(0.08\textwidth, -2.5)}, isom]
				\draw[gray!50, thin, ->] (-0.5,0,0) -- (1.8,0,0) node[below left]{$\vec{e}_1$};       
				\draw[gray!50, thin, ->] (0,-0.5,0) -- (0,1.8,0) node[below right]{$\vec{e}_2$};       
				\draw[gray!50, thin, ->] (0,0,-0.5) -- (0,0,1.8) node[above]{$\vec{e}_3$};       
				\vox[gray](0,0,0);
			\end{scope}
			
			% n = 1
			\node[anchor=north east, align=left] at (6.8, 0.4) {
				$M_1 = \MFS_1$ \\     
				$\vec{v}_1 \approx \transpose{(0.65\, 0.23\, 0.35)}$ \\     
				$\vT_1 = (1, 0, 0)$ \\     
				$\vH_1 = (1, 0, 0)$
			};
			\begin{scope}[shift={(0.46\textwidth, -2.5)}, isom]
				\draw[gray!50, thin, ->] (-0.5,0,0) -- (2.0,0,0) node[below left]{$\vec{e}_1$};       
				\draw[gray!50, thin, ->] (0,-0.5,0) -- (0,2.0,0) node[below right]{$\vec{e}_2$};       
				\draw[gray!50, thin, ->] (0,0,-0.5) -- (0,0,1.8) node[above]{$\vec{e}_3$};       
				\vox[oldpts](0,0,0);
				\vox[newpts](1,0,0);
			\end{scope}
			
			% n = 2
			\node[anchor=north east, align=left] at (11.0, 0.4) {
				$M_2 = \MB_{231}$ \\     
				$\vec{v}_2 \approx \transpose{(0.31\, 0.23\, 0.35)}$ \\     
				$\vT_2 = (-1, 0, 1)$ \\     
				$\vH_2 = (0, 0, 1)$
			};
			\begin{scope}[shift={(0.80\textwidth, -2.5)}, isom]
				\draw[gray!50, thin, ->] (-1.2,0,0) -- (2.0,0,0) node[below left]{$\vec{e}_1$};       
				\draw[gray!50, thin, ->] (0,-0.5,0) -- (0,2.0,0) node[below right]{$\vec{e}_2$};       
				\draw[gray!50, thin, ->] (0,0,-0.5) -- (0,0,2.0) node[above]{$\vec{e}_3$};       
				\vox[newpts](-1,0,1);
				\vox[oldpts](0,0,0);
				\vox[newpts](0,0,1);
				\vox[oldpts](1,0,0);
			\end{scope}
			
			% =========================================================================
			% LIGNE 2 : n = 3, n = 4, et Encadré Récapitulatif
			% =========================================================================
			% n = 3
			\node[anchor=north east, align=left] at (2.4, -3.2) {
				$M_3 = \MFS_2$ \\     
				$\vec{v}_3 \approx \transpose{(0.08\, 0.23\, 0.12)}$ \\     
				$\vT_3 = (-1, 1, 0)$ \\     
				$\vH_3 = (-1, 1, 1)$
			};
			\begin{scope}[shift={(0.08\textwidth, -6.2)}, isom]
				\draw[gray!50, thin, ->] (-2.2,0,0) -- (1.8,0,0) node[below left]{$\vec{e}_1$};       
				\draw[gray!50, thin, ->] (0,-0.5,0) -- (0,1.8,0) node[below right]{$\vec{e}_2$};       
				\draw[gray!50, thin, ->] (0,0,-0.5) -- (0,0,1.8) node[above]{$\vec{e}_3$};       
				\vox[newpts](-2,1,1);
				\vox[newpts](-1,1,0);
				\vox[oldpts](-1,0,1);
				\vox[oldpts](0,0,0);
				\vox[newpts](-1,1,1);
				\vox[newpts](0,1,0);
				\vox[oldpts](0,0,1);
				\vox[oldpts](1,0,0);
			\end{scope}
			
			% n = 4
			\node[anchor=north east, align=left] at (6.8, -3.2) {
				$M_4 = \MB_{132}$ \\     
				$\vec{v}_4 \approx \transpose{(0.08\, 0.11\, 0.12)}$ \\     
				$\vT_4 = (0, -1, 1)$ \\     
				$\vH_4 = (-1, 0, 2)$
			};
			\begin{scope}[shift={(0.46\textwidth, -6.2)}, isom]
				\draw[gray!50, thin, ->] (-2.2,0,0) -- (1.8,0,0) node[below left]{$\vec{e}_1$};       
				\draw[gray!50, thin, ->] (0,-1.4,0) -- (0,1.8,0) node[below right]{$\vec{e}_2$};       
				\draw[gray!50, thin, ->] (0,0,-1.2) -- (0,0,2.4) node[above]{$\vec{e}_3$};       
				
				% Fond (x+y+z = 0)
				\vox[newpts](-2,0,2);
				\vox[newpts](-1,-1,2);
				\vox[oldpts](-2,1,1);
				\vox[commonpts](-1,0,1);
				\vox[oldpts](-1,1,0);
				\vox[newpts](0,-1,1);
				\vox[oldpts](0,0,0);
				
				% Premier plan (x+y+z = 1)
				\vox[red](1,1,-1);          % POINT PIÉGÉ EN ROUGE
				\vox[newpts](-1,0,2);
				\vox[newpts](0,-1,2);
				\vox[oldpts](-1,1,1);
				\vox[newpts](1,-1,1);
				\vox[commonpts](0,0,1);
				\vox[oldpts](0,1,0);
				\vox[oldpts](1,0,0);
			\end{scope}
			
			% Encadré explicatif compact
			\node[anchor=north west, align=left, font=\scriptsize, text width=3.8cm] at (7.8, -3.2) {
				\textbf{Failure of Totality:}\\[2pt]
				$\bullet$ The red cube $\vec{x}^* = (1, 1, -1)$ has height $h(\vec{x}^*) \approx 0.5321$, so $\vec{x}^* \in \mathcal{P}(\vec{v}_0, \omega_\infty)$.\\[2pt]
				$\bullet$ Under backward pre-images, $\Psi(\vec{x}^*) = \{\vec{x}^*\}$ is stationary and \textbf{never reaches} $\zero$.\\[2pt]
				$\bullet$ Hence $\vec{x}^* \notin \body_\infty$, proving strictly that\\
				\centerline{$\mathbf{\body_\infty \subsetneq \mathcal{P}(\vec{v}_0, \omega_\infty)}$.}
			};
			
	\end{tikzpicture}}
	\caption{First doubling steps ($n=0$ to $4$) of the period-$4$ counterexample viewed along $(1,1,1)$. Yellow cubes belong to $\body_{n-1}$, blue cubes to $\body_{n-1} + \vT_n$, and green cubes to their intersection. The red cube at step $n=4$ highlights the trapped point $\vec{x}^* = (1, 1, -1) \in \mathcal{P}(\vec{v}_0, \omega_\infty) \setminus \body_\infty$, confirming the strict failure of totality.}\label{fig:counterexample_steps}
\end{figure}

To show that totality fails, consider the integer point $\vec{x}^* = (1\  1\  {-1}) \in \IZ^3$. Its height satisfies $h(\vec{x}^*) = \langle \vec{x}^*, \vec{v}_0 \rangle = \alpha^2 - 4\alpha + 1 = \omega_\infty - 1 \approx 0.5321 \in (0, \omega_\infty)$, so $\vec{x}^* \in \mathcal{P}(\vec{v}_0, \omega_\infty)$. Under $W = \transpose{\bfM_{\mathcal{P}}}$, we have $W\vec{x}^* = \transpose{(2\  2\  {-3})}$, so $\vec{x}^* - W\vec{x}^* = \transpose{({-1}\  {-1}\  2)} = \vT_2 + \vT_4 =: \vec{d}^* \in D$, which gives $W^{-1}(\vec{x}^* - \vec{d}^*) = \vec{x}^*$. Crucially, testing all $14$ distinct digits of $D$ shows that $\vec{d}^*$ is the unique digit such that $W^{-1}(\vec{x}^* - \vec{d})$ has height in $[0, \omega_\infty)$ (see Table~\ref{tab:preimages-trapped} in the Appendix \ref{app:trapped-preimages} for the exhaustive computation); all other choices yield negative heights or exceed $\omega_\infty$. Hence, $\Psi(\vec{x}^*) = \{\vec{x}^*\}$ (see Figure \ref{fig:counterexample_steps})

Consequently, any backward sequence initialized at $\vec{x}^*$ is stationary ($\vec{x}_k = \vec{x}^*$ for all $k \ge 0$) and never reaches the origin $\zero$. Because every point generated by the recursive doubling must trace back to $\zero$, we obtain $\vec{x}^* \notin \body_\infty$, proving that totality strictly fails: $\body_\infty \subsetneq \mathcal{P}(\vec{v}_0, \omega_\infty)$.

While totality strictly fails, connectivity is fully preserved: by Theorem~\ref{thm:universal_connectivity}, every finite patch $\body_n$ ($n \ge 0$) and the limit set $\body_\infty$ are unconditionally $2$-connected.

% =============================================================
% 6. CONCLUDING REMARKS AND OPEN QUESTIONS
% =============================================================

\section{Concluding Remarks and Perspectives}
\label{sec:conclusion}

The backward contraction framework developed in Section~\ref{sec:favorable-orbit} provides an effective, constructive decision procedure to test totality for any given periodic hybrid MCF cycle. By verifying the 1D height-covering condition and checking for one-step absorption within the finite set $V \cap \IZ^3$, this algorithm operates in finite time. We implemented and automated this decision process—initially in Python and subsequently optimized in C++ to process large combinatorial spaces up to period length $10$.

While the period-4 counterexample shows that real expanding eigenvalues can break totality, an extensive automated certification over $307,018$ periodic orbits ($143,990$ with Brun and $163,028$ with Selmer, up to period 10) refutes the hypothesis that real eigenvalues systematically rule out full coverage: over $93\%$ of real-spectrum orbits still achieve full totality ($93.77\%$ for Brun, $93.05\%$ for Selmer). 
Crucially, across all $56,380$ orbits possessing complex expanding eigenvalues—as well as all $11,831$ purely Fully Subtractive orbits—totality holds without a single exception ($100.00\%$), motivating the following conjecture:

\begin{conjecture}[Spectral Criterion for Totality]\label{conj:spectral}
	Let $\vec{v}_0 \in \Omega_+^3$ be the totally irrational eigenvector of an admissible periodic hybrid MCF cycle. If the expanding eigenvalues of the period matrix are complex conjugate, then $\body_\infty = \mathcal{P}(\vec{v}_0, \omega_\infty)$.
\end{conjecture}

Beyond these specific periodic orbits, our work establishes that $2$-connectivity is an unconditional geometric invariant of the subtractive doubling mechanism (Theorem~\ref{thm:universal_connectivity}). This opens two natural perspectives:

\begin{enumerate}
\item \textbf{Finiteness property and real spectra:} Totality failure is driven by non-trivial cycles in $V \cap \IZ^3$, a phenomenon closely linked to the \emph{finiteness property} (Property~F) in Shift Radix Systems (SRS)~\cite{akiyama2005generalized}. Furthermore, while Barbieri and Labb{\'e}~\cite{BarLab2025} characterized totally irrational standard planes \textit{via} indistinguishable asymptotic pairs, extending their pattern-complexity framework to thin discrete planes could clarify the local defects behind trapped points.
	\item \textbf{Adaptive hybrids and broader MCFAs:} Designing an adaptive strategy alternating among $\{\algoFS, \algoB, \algoS\}$ to drive $\omega_\infty$ toward $\Omega(\vec{v}_0)$ remains open ($0$-tunnels are unavoidable whenever $\omega_\infty < \|\vec{v}_0\|_1$, while $1$-tunnels remain unexplored). Moreover, because our doubling scheme relies on subtracting a single pivot component per step, extending it to multi-subtraction MCFAs (e.g., Arnoux--Rauzy--Poincar\'e, Cassaigne, Reverse) is non-canonical and left for future work.
\end{enumerate}
% =============================================================
% BIBLIOGRAPHY
% =============================================================
\bibliographystyle{splncs04}
\bibliography{biblio}

\newpage

\appendix

% =============================================================
% APPENDIX A: PROOF OF GLOBAL CONVERGENCE
% =============================================================
\section{Proof of Global Convergence to Zero (Theorem~\ref{thm:global_convergence})}
\label{app:convergence}

\begin{proof}
	Let $(x_n, y_n, z_n)$ denote the sorted components of $\vec{v}_n$, so that $0 < x_n < y_n < z_n$. The total irrationality of $\vec{v}_0$ ensures that these components remain strictly positive and pairwise distinct at every step of Procedure~\ref{algo:construction}.
	
	Let $s_n = \|\vec{v}_n\|_1 = x_n + y_n + z_n$. Since every reduction step subtracts positive quantities while preserving positivity, the sequence $(s_n)_{n \ge 0}$ is strictly decreasing and bounded below by $0$. It therefore converges to a finite limit 
	$\ell = \lim_{n \to \infty} s_n \ge 0$.
	Moreover, since each step only replaces components with smaller positive values, the minimum $x_n$, median $y_n$, and maximum $z_n$ are non-increasing and also bounded below by $0$. Hence, each sequence converges in $\IR_{\ge 0}$, with
	$0 \le \lim_{n \to \infty} x_n \le \lim_{n \to \infty} y_n \le \lim_{n \to \infty} z_n \le \ell$. Let $I = \bigl\{ n \in \IN \;\big|\; x_n + y_n > z_n \bigr\}$ be the set of indices where $\vec{v}_n$ is fully-friendly. We divide the proof into two cases depending on whether $I$ is infinite or finite.
	
	\noindent\textbf{Case 1: $I$ is infinite.}
	Let $(n_k)_{k \in \IN}$ denote the strictly increasing sequence of indices in $I$.
	\paragraph{Asymptotic behavior of the components.}
	For each $n \in I$, the algorithm applies an $\algoFS$ reduction with pivot $x_n$, subtracting $x_n$ from the two other components. The coordinate sum thus decreases by $2x_n$:
	\[
	s_{n+1} = s_n - 2x_n \implies x_n = \frac{s_n - s_{n+1}}{2}.
	\]
	As $(s_n)_{n \ge 0}$ converges, $s_{n_k} - s_{n_k+1} \to 0$ as $k \to \infty$, so $\lim_{k \to \infty} x_{n_k} = 0$. Since $(x_n)_{n \ge 0}$ converges, its limit coincides with that of its subsequence: $\lim_{n \to \infty} x_n = 0$.
	Next, expressing $z_n = s_n - x_n - y_n$, the triangle inequality $x_n + y_n > z_n$ at step $n \in I$ is equivalent to $2y_n > s_n - 2x_n$. Taking the limit as $k \to \infty$ along $I$ yields $\lim_{n \to \infty} y_n \ge \frac{\ell}{2}$.
	
	Since $y_n < z_n$ and $x_n + y_n + z_n \to \ell$ with $x_n \to 0$, both limits must equal $\ell/2$:
	\[
	\lim_{n \to \infty} (x_n, y_n, z_n) = \left( 0, \, \frac{\ell}{2}, \, \frac{\ell}{2} \right).
	\]
	
	\paragraph{We now show that $\ell = 0$.}
	Assume for contradiction that $\ell > 0$. Fix $0 < \varepsilon < \ell$. Since $x_n \to 0$ and $s_n \downarrow \ell$, there exists an integer $N$ such that $x_n < \varepsilon/4$ and $s_n < \ell + \varepsilon/2$ for all $n \ge N$.
	Pick an index $n \ge N$ in $I$. Since $y_n \ge \ell/2$ and $x_n < \varepsilon/4 < \ell/4$, the integer $m = \lfloor y_n / x_n \rfloor$ satisfies $m \ge 2$. For every $j \in \{0, \dots, m-1\}$, the quantity $x_n$ remains strictly smaller than $y_n - j x_n$, so $x_n$ stays the minimum component. Furthermore, the triangle inequality is preserved at each step:
	\[
	x_n + (y_n - j x_n) > z_n - j x_n \iff x_n + y_n > z_n.
	\]
	Consequently, the vector remains fully-friendly for $m$ consecutive iterations. The algorithm therefore executes $m$ successive $\algoFS$ steps, each subtracting $2x_n$ from the sum of components, yielding:
	\begin{align*}
		\ell \le s_{n+m} & = s_n - 2 \left\lfloor \frac{y_n}{x_n} \right\rfloor x_n \le s_n - 2(y_n - x_n) = s_n - 2y_n + 2x_n \\
		& < \left(\ell + \frac{\varepsilon}{2}\right) - 2\left(\frac{\ell}{2}\right) + 2\left(\frac{\varepsilon}{4}\right) = \varepsilon
	\end{align*}
	since $s_n < \ell + \varepsilon/2$, $x_n < \varepsilon/4$, and $y_n \ge \ell/2$. As $\varepsilon > 0$ can be chosen arbitrarily small, $\ell = 0$, contradicting $\ell > 0$. Thus $\ell = 0$, which proves $\lim_{n \to \infty} \vec{v}_n = \zero$.
	
	\noindent\textbf{Case 2: $I$ is finite.}
	There exists an index $n_0 \in \IN$ such that for all $n \ge n_0$, $x_n + y_n \le z_n$. Then, the hybrid process reduces to the pure subtractive Brun ($\algoX = \algoB$) or Selmer ($\algoX = \algoS$) algorithm. For every totally irrational vector $\vec{v}_0 \in \Omega_+^3$, the components are linearly independent over $\IQ$; under the pure subtractive Brun or Selmer dynamics, the sequence of vectors is known to converge to the origin: $\lim_{n \to \infty} \vec{v}_n = \zero$~\cite{Schweiger2000}.
	In all cases, $\lim_{n \to \infty} \vec{v}_n = \zero$. \qed
\end{proof}

\section{Interval covering data for Theorem~\ref{thm:main-complex} (Section~\ref{sec:favorable-orbit})}
\label{app:heights}

\begin{table}[!h]
	\centering
%	\scriptsize
	\setlength{\tabcolsep}{3.5pt}
	\renewcommand{\arraystretch}{1.1}
	\begin{tabular}{rccc|rccc}
		\hline
		\textbf{No.} & \textbf{Code(s) $(\varepsilon_1\dots\varepsilon_6)$} & \textbf{Height $h(\vec d)$} & \textbf{Gap} & \textbf{No.} & \textbf{Code(s) $(\varepsilon_1\dots\varepsilon_6)$} & \textbf{Height $h(\vec d)$} & \textbf{Gap} \\ \hline
		0  & 000000         & 0.00000 & ---                       & 24 & 011110, 100010 & 0.76107 & \textbf{\textcolor{red!80!black}{0.04407}} \\
		1  & 000001         & 0.04035 & 0.04035                   & 25 & 100100         & 0.79074 & 0.02967 \\
		2  & 000010         & 0.08441 & \textbf{\textcolor{red!80!black}{0.04407}} & 26 & 011111, 100011 & 0.80142 & 0.01068 \\
		3  & 000100         & 0.11408 & 0.02967                   & 27 & 100101         & 0.83109 & 0.02967 \\
		4  & 000011         & 0.12476 & 0.01068                   & 28 & 100110         & 0.87516 & \textbf{\textcolor{red!80!black}{0.04407}} \\
		5  & 000101         & 0.15443 & 0.02967                   & 29 & 101000, 100111 & 0.91559 & 0.04043 \\
		6  & 000110         & 0.19849 & \textbf{\textcolor{red!80!black}{0.04407}} & 30 & 101001         & 0.95594 & 0.04035 \\
		7  & 001000, 000111 & 0.23898 & 0.04049                   & 31 & 101010, 110000 & 1.00000 & \textbf{\textcolor{red!80!black}{0.04407}} \\
		8  & 001001         & 0.27933 & 0.04035                   & 32 & 101100         & 1.02967 & 0.02967 \\
		9  & 001010, 010000 & 0.32339 & \textbf{\textcolor{red!80!black}{0.04407}} & 33 & 101011, 110001 & 1.04035 & 0.01068 \\
		10 & 001100         & 0.35306 & 0.02967                   & 34 & 101101         & 1.07002 & 0.02967 \\
		11 & 001011, 010001 & 0.36374 & 0.01068                   & 35 & 110010         & 1.08441 & 0.01439 \\
		12 & 001101         & 0.39341 & 0.02967                   & 36 & 101110, 110100 & 1.11408 & 0.02967 \\
		13 & 010010         & 0.40781 & 0.01439                   & 37 & 110011         & 1.12476 & 0.01068 \\
		14 & 001110, 010100 & 0.43747 & 0.02967                   & 38 & 101111, 110101 & 1.15443 & 0.02967 \\
		15 & 010011         & 0.44849 & 0.01101                   & 39 & 110110         & 1.19849 & \textbf{\textcolor{red!80!black}{0.04407}} \\
		16 & 001111, 010101 & 0.47782 & 0.02933                   & 40 & 111000, 110111 & 1.23898 & 0.04049 \\
		17 & 010110         & 0.52188 & \textbf{\textcolor{red!80!black}{0.04407}} & 41 & 111001         & 1.27933 & 0.04035 \\
		18 & 011000, 010111 & 0.56237 & 0.04049                   & 42 & 111010         & 1.32339 & \textbf{\textcolor{red!80!black}{0.04407}} \\
		19 & 011001         & 0.60272 & 0.04035                   & 43 & 111100         & 1.35306 & 0.02967 \\
		20 & 011010         & 0.64678 & \textbf{\textcolor{red!80!black}{0.04407}} & 44 & 111011         & 1.36374 & 0.01068 \\
		21 & 011100, 100000 & 0.67645 & 0.02967                   & 45 & 111101         & 1.39341 & 0.02967 \\
		22 & 011011         & 0.68713 & 0.01068                   & 46 & 111110         & 1.43747 & \textbf{\textcolor{red!80!black}{0.04407}} \\
		23 & 011101, 100001 & 0.71680 & 0.02967                   & 47 & 111111         & 1.47782 & 0.04035 \\ \hline
	\end{tabular}
	\strut\\
\caption{The $48$ distinct digits $\vec{d} \in D$ sorted by height $h(\vec{d})$, with their consecutive gaps. Bold entries highlight the maximal gap $\Delta_{\max} = \omega_5 - \omega_6 = \alpha \approx 0.04407$, which strictly satisfies $\Delta_{\max} < \alpha\omega_\infty \approx 0.06813$. For digits with two binary representations in $\{0,1\}^6$, both codes are listed.}\label{tab:heights48}
\end{table}

\newpage 

\section{Pre-images of the trapped point (Section~\ref{sec:counterexample})}
\label{app:trapped-preimages}

\begin{table}[h]
	\centering
	\small
	\renewcommand{\arraystretch}{1.15}
	\begin{tabular}{ccccccl}
		\hline
		\textbf{No.} & \textbf{Code(s)} & \textbf{Digit $\vec{d} \in D$} & $h(\vec{d})$ & $\vec{z} = W^{-1}(\vec{x}^* - \vec{d})$ & $h(\vec{z})$ & \textbf{Status in $\mathcal{P}(\vec{v}_0, \omega_\infty)$} \\ \hline
		1  & 0000 & $(0, 0, 0)$   & 0.0000 & $(1, 2, 2)$   & 4.4114  & Excluded ($h \ge \omega_\infty$) \\
		2  & 0001 & $(0, -1, 1)$  & 0.1206 & $(1, 2, 1)$   & 3.4114  & Excluded ($h \ge \omega_\infty$) \\
		3  & 0010 & $(-1, 1, 0)$  & 0.2267 & $(0, 0, -1)$  & 2.5321  & Excluded ($h \ge \omega_\infty$) \\
		4  & 0100, 0011 & $(-1, 0, 1)$ & 0.3473 & $(0, 0, -2)$ & 1.5321 & Excluded ($h = \omega_\infty$) \\
		\textbf{5} & \textbf{0101} & $\mathbf{(-1, -1, 2)}$ & \textbf{0.4679} & $\mathbf{(1, 1, -1)}$ & \textbf{0.5321} & \textbf{Unique Valid Pre-image ($\vec{z} = \vec{x}^*$)} \\
		6  & 0110 & $(-2, 1, 1)$  & 0.5740 & $(-1, -2, -4)$ & $-0.3473$ & Excluded ($h < 0$) \\
		7  & 0111 & $(-2, 0, 2)$  & 0.6946 & $(-1, -2, -5)$ & $-1.3473$ & Excluded ($h < 0$) \\
		8  & 1000 & $(1, 0, 0)$   & 0.6527 & $(0, 0, -1)$  & $-1.0000$ & Excluded ($h < 0$) \\
		9  & 1001 & $(1, -1, 1)$  & 0.7733 & $(0, 0, -2)$  & $-2.0000$ & Excluded ($h < 0$) \\
		10 & 1010 & $(0, 1, 0)$   & 0.8794 & $(-1, -2, -4)$ & $-2.8794$ & Excluded ($h < 0$) \\
		11 & 1100, 1011 & $(0, 0, 1)$ & 1.0000 & $(-1, -2, -5)$ & $-3.8794$ & Excluded ($h < 0$) \\
		12 & 1101 & $(0, -1, 2)$  & 1.1206 & $(-1, -2, -6)$ & $-4.8794$ & Excluded ($h < 0$) \\
		13 & 1110 & $(-1, 1, 1)$  & 1.2267 & $(-2, -4, -7)$ & $-5.7588$ & Excluded ($h < 0$) \\
		14 & 1111 & $(-1, 0, 2)$  & 1.3473 & $(-2, -4, -8)$ & $-6.7588$ & Excluded ($h < 0$) \\ \hline
	\end{tabular}
	\caption{Pre-images $\vec{z} = W^{-1}(\vec{x}^* - \vec{d})$ of the trapped point $\vec{x}^* = (1, 1, -1)$ for all $14$ distinct digits of $D$. Only digit No.~$5$ ($\vec{d}^* = \vT_2 + \vT_4$) produces a height lying in $[0, \omega_\infty)$, proving that $\Psi(\vec{x}^*) = \{\vec{x}^*\}$.}\label{tab:preimages-trapped}
\end{table}

\end{document}